\documentclass[11pt]{amsart}
\usepackage[margin=1in]{geometry}
\usepackage{amsmath,amssymb,amsthm,mathtools}
\usepackage{enumitem}
\usepackage{booktabs}
\usepackage[colorlinks=true,linkcolor=blue,citecolor=blue]{hyperref}

\newtheorem{theorem}{Theorem}[section]
\newtheorem{lemma}[theorem]{Lemma}
\newtheorem{proposition}[theorem]{Proposition}
\newtheorem{corollary}[theorem]{Corollary}
\newtheorem{mainthm}{Theorem}

\theoremstyle{definition}
\newtheorem{definition}[theorem]{Definition}
\newtheorem{example}[theorem]{Example}
\newtheorem{problem}[theorem]{Problem}
\theoremstyle{remark}
\newtheorem{remark}[theorem]{Remark}
\numberwithin{equation}{section}

\newcommand{\R}{\mathbb{R}}
\newcommand{\N}{\mathbb{N}}
\newcommand{\eps}{\varepsilon}
\newcommand{\fb}{\mathfrak b}
\newcommand{\addN}{\operatorname{add}(\mathcal N)}
\newcommand{\othree}{\mathrm{o}_3}
\newcommand{\ocv}{\xrightarrow{\,\othree\,}}
\newcommand{\IL}{\textup{(IL)}}
\newcommand{\SDP}{\textup{(SDP)}}
\newcommand{\SOC}{\textup{(SOC)}}
\newcommand{\CIP}{\textup{(CIP)}}

\begin{document}

\title[Nets in vector metric spaces]{Nets in vector metric spaces:\\ the iterated limit axiom, order continuity and net completions}

\author{C\"uneyt \c{C}ev\.{\i}k}
\address{Department of Mathematics, Faculty of Science, Gazi University, Ankara, Turkey}
\email{ccevik@gazi.edu.tr}


\begin{abstract}
We study order convergence of nets ($\othree$-convergence) in ordered vector spaces and in vector metric spaces with values in them, focusing on Kelley's iterated limit axiom \IL\ and on completions by Cauchy nets. For an Archimedean ordered vector space $E$ with generating cone we show that \IL\ holds, equivalently, that $\othree$-convergence is topological, if and only if $E$ has an order unit whose norm is order continuous; $\othree$-convergence is then norm convergence. Infinite-dimensional spin factors have this property, whereas an Archimedean vector lattice has it only if it is finite-dimensional. For infinite-dimensional Banach lattices with order continuous norm we determine how large the outer index set of a failing iterated limit must be. Its least cardinality is the least cardinality of a set of positive elements that is not contained in a principal ideal. This cardinal lies between $\aleph_1$ and the bounding number $\fb$; it equals $\fb$ for $c_0$, the additivity of the Lebesgue null ideal for $\ell^p$ and $L^p[0,1]$ ($1\le p<\infty$), and $\aleph_1$ for spaces without weak unit. Completions by Cauchy nets behave differently from \IL. For an Archimedean vector lattice $E$, every $E$-valued vector metric space has such a completion if and only if $E$ is Dedekind complete and has the sequential diagonal property and the countable sup property; the completion then coincides with the completion by Cauchy sequences. For Banach lattices this means that the norm is order continuous, and for $E=\R^A$ that $A$ is countable.
\end{abstract}

\maketitle

\section{Introduction}\label{sec:intro}

Order convergence of sequences in an ordered vector space $E$ is well understood in many respects. Its diagonal behaviour is governed by the sequential diagonal property \SDP, the classical diagonal property for order convergence (in vector lattices, equivalently, the strong Egoroff property \cite[Theorem~3.9]{Dod74}), which together with order Cauchy completeness \SOC\ characterises the value spaces for which all vector metric spaces \cite{CA09} have completions \cite{DC}. For nets, the natural notion is $\othree$-convergence \cite{AS05}, \cite[Section~3.7]{KvG19}, in which a net converges if it is eventually dominated by each member of a net that decreases to $0$ and has its own index set (Definition~\ref{def:o3}). One dominating net suffices in Vulikh's original two-sided definition \cite[Proposition~3.7.2]{KvG19}, and o-, o2- and $\othree$-convergence of nets have the same closed sets \cite[Theorem~3.7.6]{KvG19}. It is known that order convergence of nets is not topological in infinite-dimensional Archimedean vector lattices \cite{DEM}, \cite[Corollary~10.11]{OTvdW}. We study this phenomenon in ordered vector spaces, determine how large a counterexample must be, and describe its consequences for vector metric spaces and their completions.

Kelley \cite{Kel55} characterised the convergence classes of nets that come from a topology. The decisive axiom is the iterated limit axiom \IL, which states that an iterated limit can be obtained as a limit along a diagonal net (Definition~\ref{def:IL}); by \cite[Theorem~7.8]{OTvdW}, a net convergence structure is topological if and only if it satisfies this axiom. Our first result describes the value spaces in which it holds. For an order unit $u$ of $E$ we denote by $\|\cdot\|_u$ the order unit norm.

\begin{mainthm}[Theorem~\ref{thm:IL} and Corollary~\ref{cor:VL}]\label{thmA}
Let $E$ be an Archimedean ordered vector space with generating cone. The following are equivalent:
\begin{enumerate}[label=\textup{(\roman*)}]
\item $\othree$-convergence of nets in $E$ satisfies \IL;
\item $\othree$-convergence of nets in $E$ is topological;
\item $\othree$-convergence of nets in every $E$-valued vector metric space satisfies \IL;
\item $\othree$-convergence of nets in every $E$-valued vector metric space is topological;
\item $E$ has an order unit $u$, and $\|a_\gamma\|_u\to 0$ for every net $a_\gamma\downarrow 0$ in $E$.
\end{enumerate}
In this case, $\othree$-convergence of nets in $E$ is convergence in the order unit norm. An Archimedean vector lattice has these properties if and only if it is finite-dimensional.
\end{mainthm}

The lattice structure is the obstruction: every spin factor, of any dimension, has the properties of Theorem~\ref{thmA} (Example~\ref{ex:spin}). The proof rests on two simple constructions. If $E$ has no order unit, then the iterated limit of the sequences $(\frac1nu)_n$, $u\in E_+$, cannot be obtained along the diagonal net (Proposition~\ref{prop:nounit}). If a norm with normal cone is not order continuous, then there is a failing iterated limit with outer index set $\N$ (Proposition~\ref{prop:nonsigma}).

The second construction applies to every Banach lattice whose norm is not order continuous. If the norm is order continuous, then the outer index set of a failing iterated limit must be uncountable, and its least cardinality is the cardinal $\fb(E)$, the least cardinality of a subset of $E_+$ that is not contained in a principal ideal (Definition~\ref{def:bE}). We compare it with the bounding number $\fb$ and with the additivity $\addN$ of the ideal of Lebesgue null sets.

\begin{mainthm}[Theorems~\ref{thm:size} and \ref{thm:values}]\label{thmB}
Let $E$ be an infinite-dimensional Banach lattice with order continuous norm. Then $\fb(E)$ is the least cardinality of the outer index set of a failing iterated limit for $\othree$-convergence of nets in $E$, and $\aleph_1\le\fb(E)\le\fb$. Moreover,
\[
\fb(c_0)=\fb\qquad\text{and}\qquad\fb(\ell^p)=\fb(L^p[0,1])=\addN\quad(1\le p<\infty),
\]
and $\fb(E)=\aleph_1$ if $E$ has no weak unit, for instance for $c_0(\Gamma)$ and $\ell^p(\Gamma)$ with uncountable $\Gamma$.
\end{mainthm}

Completions by Cauchy nets, in contrast, exist in many spaces in which \IL\ fails.

\begin{mainthm}[Theorem~\ref{thm:nec} and Corollary~\ref{cor:BLcompl}]\label{thmC}
Let $E$ be an Archimedean vector lattice. Every $E$-valued vector metric space has a completion by Cauchy nets if and only if $E$ is Dedekind complete and has \SDP\ and the countable infimum property \CIP. The completion is then unique up to isometry, and it coincides with the completion by Cauchy sequences. For a Banach lattice $E$ the condition means that the norm is order continuous, and for $E=\R^A$ that $A$ is countable.
\end{mainthm}

Here \CIP\ is the countable sup property, formulated for nets that decrease to $0$ (Definition~\ref{def:CIP}). Sufficiency holds more generally for Archimedean ordered vector spaces with \SOC, \SDP\ and \CIP\ (Theorem~\ref{thm:completion}). Thus completions by Cauchy nets exist for all vector metrics with values in $\ell^p$ $(1\le p<\infty)$, $\R^{\N}$ or $L^0[0,1]$, although \IL\ fails in these spaces. The space $C(\N^*)$ with $\N^*=\beta\N\setminus\N$ separates the two kinds of completions: all $C(\N^*)$-valued vector metric spaces have completions by Cauchy sequences, but not all of them have completions by Cauchy nets (Example~\ref{ex:Nstar}).

\section{Preliminaries}\label{sec:prelim}

Throughout, $E$ is a real ordered vector space with cone $E_+$, and $a_\gamma\downarrow 0$ means that the net $(a_\gamma)$ decreases and has infimum $0$. Directed sets are partially ordered. The cone is \emph{generating} if $E=E_+-E_+$, and $E$ is \emph{Archimedean} if $nx\le y$ for all $n\in\N$ implies $x\le 0$. For $u\in E_+$ let
\[
I_u=\{x\in E:-\lambda u\le x\le\lambda u\text{ for some }\lambda\ge 0\}
\]
be the \emph{principal ideal} generated by $u$; if $I_u=E$, then $u$ is an \emph{order unit}. Note that $x\in I_u\cap E_+$ implies $I_x\subseteq I_u$. If $u$ is an order unit of an Archimedean space $E$, then $\|x\|_u=\min\{\lambda\ge 0:-\lambda u\le x\le\lambda u\}$ defines the \emph{order unit norm}, and $-a\le x\le a$ implies $\|x\|_u\le\|a\|_u$.

A cone in a normed space is \emph{normal} if there is $C>0$ with $\|x\|\le C\|y\|$ whenever $0\le x\le y$; for the order unit norm one can take $C=1$. A norm on $E$ is \emph{order continuous} if $\|a_\gamma\|\to 0$ for every net $a_\gamma\downarrow 0$, and \emph{$\sigma$-order continuous} if this holds for sequences. An \emph{ordered Banach space} is a Banach space ordered by a closed cone; it is Archimedean. For Banach lattices we need the following consequence of order continuity.

\begin{lemma}\label{lem:disjoint}
Let $E$ be a Banach lattice with order continuous norm. Then every order bounded disjoint sequence in $E$ is norm null.
\end{lemma}

\begin{proof}
This is part of \cite[Theorem~2.4.2]{MN91}, by which order continuity of the norm is equivalent to $E$ being Dedekind $\sigma$-complete with $\sigma$-order continuous norm, and to every order bounded disjoint sequence in $E_+$ being norm null.
\end{proof}

We use the following convergence of nets.

\begin{definition}\label{def:o3}
A net $(x_\lambda)_{\lambda\in\Lambda}$ in $E$ \emph{$\othree$-converges} to $x$, written $x_\lambda\ocv x$, if there is a net $(a_\gamma)_{\gamma\in\Gamma}$ with $a_\gamma\downarrow 0$ such that for every $\gamma$ there is $\lambda_\gamma$ with $\pm(x_\lambda-x)\le a_\gamma$ for all $\lambda\ge\lambda_\gamma$. The net $(a_\gamma)$ is then called a \emph{dominating net}.
\end{definition}

For a net $(h_\lambda)$ in $E_+$, $h_\lambda\ocv 0$ means that there is a net $a_\gamma\downarrow 0$ such that, for every $\gamma$, eventually $h_\lambda\le a_\gamma$; we then call $(h_\lambda)$ \emph{$\othree$-null}. Limits for $\othree$-convergence are unique, and if $h_\lambda\ocv 0$ and $h'_\mu\ocv 0$ in $E_+$, then $h_\lambda+h'_\mu\ocv 0$ over the product index set, with dominating net $(a_\gamma+a'_\delta)_{(\gamma,\delta)}$; see \cite[Proposition~3.4]{VC}. In a vector lattice, $x_\lambda\ocv x$ if and only if $|x_\lambda-x|\ocv 0$.

Vector metrics are defined as in \cite{CA09,VC}.

\begin{definition}\label{def:vm}
An \emph{$E$-valued vector metric} on a set $X$ is a map $d\colon X\times X\to E$ such that, for all $x,y,z\in X$,
\begin{enumerate}[label=\textup{(VM\arabic*)}]
\item $d(x,y)=0$ if and only if $x=y$;
\item $d(x,y)\le d(x,z)+d(y,z)$.
\end{enumerate}
A net $(x_\lambda)$ in $X$ converges to $x$ \emph{in $d$-$\othree$} if $d(x_\lambda,x)\ocv 0$. A sequence $(x_n)$ converges to $x$ \emph{in the sequential sense} if $d(x_n,x)\le a_n$ for some sequence $a_n\downarrow 0$. It is a \emph{Cauchy sequence} if $d(x_n,x_{n+p})\le a_n$ for all $n,p$ and some sequence $a_n\downarrow 0$, and $X$ is \emph{sequentially complete} if every Cauchy sequence converges in the sequential sense.
\end{definition}

A vector metric $d$ is symmetric, takes values in $E_+$ and satisfies $\pm(d(x,z)-d(y,z))\le d(x,y)$ for all $x,y,z\in X$ \cite[Lemma~3.2]{VC}. A \emph{sequential completion} of $X$ is a sequentially complete $E$-valued vector metric space $\hat X$ with an isometric map $\iota\colon X\to\hat X$ such that every point of $\hat X$ is the limit of a sequence in $\iota(X)$ \cite[Definition~2.5]{DC}. Two properties of $E$ govern the existence of sequential completions.

\begin{definition}[{\cite[Definition~3.1]{DC}}]\label{def:SOC-SDP}
The space $E$ has the property \SOC\ if every order Cauchy sequence converges, that is, if $\pm(x_n-x_{n+p})\le a_n$ for all $n,p$ and some sequence $a_n\downarrow 0$ implies $\pm(x_n-x)\le b_n$ for some $x\in E$ and some sequence $b_n\downarrow 0$. It has the property \SDP\ if for every family $(a^k_n)$ in $E$ with $a^k_n\downarrow_n0$ for each $k$ there are $n_k\in\N$ and a sequence $e_k\downarrow 0$ with $a^k_{n_k}\le e_k$ for all $k$.
\end{definition}

Dedekind complete vector lattices have \SOC\ \cite[Proposition~3.5]{DC}. If $E\ne\{0\}$ is Archimedean, then all $E$-valued vector metric spaces have sequential completions if and only if $E$ has \SOC\ and \SDP; these completions are unique up to isometry \cite[Theorem~4.8]{DC}.

Next we formulate Kelley's axiom.

\begin{definition}\label{def:IL}
Let $D$ be a directed set, $N_m$ a directed set for each $m\in D$, and $F=D\times\prod_{m\in D}N_m$ with $(m,f)\le(m',f')$ if $m\le m'$ and $f(\ell)\le f'(\ell)$ for all $\ell\in D$; $F$ is directed. For points $x_{m,n}$ the \emph{diagonal net} is $(x_{m,f(m)})_{(m,f)\in F}$. A convergence of nets satisfies the \emph{iterated limit axiom} \IL\ if $x_{m,n}\to x_m$ $(n\in N_m)$ for all $m$ and $x_m\to x$ $(m\in D)$ imply that the diagonal net converges to $x$. We write \IL$^0_E$ for the special case of nets $h_{m,n}$ in $E_+$, $\othree$-convergence and $x_m=x=0$ (so the outer net is the constant net $0$). The pair $D$, $(N_m)$ is the \emph{shape} of the iterated limit, and $D$ is its \emph{outer index set}.
\end{definition}

Convergence of nets in a topological space satisfies \IL\ \cite[Chapter~2]{Kel55}.

Finally, we recall two cardinal invariants. For sequences $f,g$ of real numbers, $f\le^*g$ means $f(k)\le g(k)$ for all but finitely many $k$. The \emph{bounding number} $\fb$ is the least cardinality of a subset of $\N^{\N}$ that is $\le^*$-unbounded, that is, not $\le^*$-bounded by an element of $\N^{\N}$. The cardinal $\addN$ is the least cardinality of a family of Lebesgue null sets in $\R$ whose union is not a null set. We have $\aleph_1\le\addN\le\fb$, and $\addN<\fb$ is consistent with the usual axioms of set theory \cite{Bla10}.

\section{The iterated limit axiom in \texorpdfstring{$E$}{E} and in \texorpdfstring{$E$}{E}-valued spaces}\label{sec:transfer}

Families in $E_+$ can be realised as distances to a fixed point.

\begin{lemma}\label{lem:star}
Let $(h_s)_{s\in S}$ be a family in $E_+$. On $X_\star=\{\xi\}\cup\{p_s:s\in S,\ h_s\ne 0\}$ put $d(p_s,\xi)=h_s$, $d(p_s,p_t)=h_s+h_t$ for $s\ne t$, and $d=0$ on the diagonal. Then $d$ is an $E$-valued vector metric. Let $\pi(s)=p_s$ if $h_s\ne 0$ and $\pi(s)=\xi$ otherwise. For a net $(s_\lambda)$ in $S$, $\pi(s_\lambda)\to\xi$ in $d$-$\othree$ if and only if $h_{s_\lambda}\ocv 0$.
\end{lemma}

\begin{proof}
For (VM2) let $P\ne Q$. If $R\in\{P,Q\}$ or $R=\xi$, then $d(P,Q)=d(P,R)+d(Q,R)$; if $R=p_r\notin\{P,Q\}$, the right-hand side exceeds the left-hand side by $2h_r\ge 0$. The convergence statement holds because $d(\pi(s),\xi)=h_s$.
\end{proof}

It suffices to study iterated limits of nets in $E_+$ with limit $0$.

\begin{proposition}\label{prop:transfer}
For an ordered vector space $E$ the following are equivalent:
\begin{enumerate}[label=\textup{(\alph*)}]
\item \IL$^0_E$ holds;
\item $d$-$\othree$-convergence of nets satisfies \IL\ in every $E$-valued vector metric space;
\item $d$-$\othree$-convergence of nets satisfies \IL\ in every space $X_\star$ of Lemma~\ref{lem:star}.
\end{enumerate}
If $E$ is a vector lattice, these are also equivalent to \IL\ for $\othree$-convergence of nets in $E$. More precisely, each implication preserves the shape $D$, $(N_m)$.
\end{proposition}

\begin{proof}
(a)$\Rightarrow$(b). Let $x_{m,n}\to x_m$ and $x_m\to x$. The nets $h_{m,n}=d(x_{m,n},x_m)$ satisfy $h_{m,n}\ocv 0$ in $n$, so by (a) $h_{m,f(m)}\ocv 0$ over $F$. The net $(m,f)\mapsto d(x_m,x)$ depends only on $m$ and is $\othree$-null over $F$ because its tails in $m$ are. Since $d(x_{m,f(m)},x)\le h_{m,f(m)}+d(x_m,x)$, the diagonal net converges to $x$.

(b)$\Rightarrow$(c) is trivial. (c)$\Rightarrow$(a). Given $h_{m,n}$ in $E_+$ with $h_{m,n}\ocv 0$ in $n$ for every $m$, apply Lemma~\ref{lem:star} with $S=\{(m,n):m\in D,\ n\in N_m\}$, $x_{m,n}=\pi(m,n)$ and $x_m=x=\xi$.

For a vector lattice, \IL$^0_E$ applied to $|x_{m,n}-x_m|$ gives \IL\ in $E$ exactly as in (a)$\Rightarrow$(b); conversely, \IL\ in $E$ contains \IL$^0_E$.
\end{proof}

\section{A characterisation of the iterated limit axiom}\label{sec:IL}

We give two constructions of failing iterated limits. The first one uses a net that decreases to $0$, but not in norm.

\begin{proposition}\label{prop:nonsigma}
Let $\|\cdot\|$ be a norm on $E$ for which $E_+$ is normal. If the norm is not order continuous, then \IL$^0_E$ fails with outer index set $D=\N$. If the norm is not even $\sigma$-order continuous, then one can take in addition $N_m=\N$ for all $m\in\N$.
\end{proposition}

\begin{proof}
Take a net $(z_\beta)_{\beta\in B}$ with $z_\beta\downarrow 0$ and $\|z_\beta\|\not\to 0$; if the norm is not $\sigma$-order continuous, take $B=\N$. There is $\eps>0$ such that every $\beta$ has some $\gamma\ge\beta$ with $\|z_\gamma\|\ge\eps$; since $0\le z_\gamma\le z_\beta$, normality gives $\|z_\beta\|\ge\eps/C$ for all $\beta$. Let $N_k=B$ and $h_{k,\beta}=kz_\beta$ for $k\in\N$; then $h_{k,\beta}\ocv 0$ in $\beta$ for each $k$. If the diagonal net were $\othree$-null, there would be $a\in E_+$ and $(k_0,f_0)$ with $kz_{f_0(k)}\le a$ for all $k\ge k_0$. Normality gives $k\eps/C\le C\|a\|$ for all $k\ge k_0$, a contradiction.
\end{proof}

The second construction uses only that there is no order unit.

\begin{proposition}\label{prop:nounit}
Let $E$ be Archimedean with generating cone and without order unit. Let $D=E_+$ with the order of $E$, let $N_u=\N$ for $u\in E_+$, and put $h_{u,n}=\frac1nu$. Then $h_{u,n}\ocv 0$ in $n$ for every $u\in E_+$, but the diagonal net is not $\othree$-null. In particular, \IL$^0_E$ fails.
\end{proposition}

\begin{proof}
The set $E_+$ is directed, since $u,v\le u+v$ for $u,v\in E_+$, and $\frac1nu\downarrow 0$ because $E$ is Archimedean. Suppose that the diagonal net $(\frac1{f(u)}u)_{(u,f)}$ is $\othree$-null. Taking one element $a$ of a dominating net, we find $u_0\in E_+$ and $f_0\colon E_+\to\N$ with $u\le f_0(u)a$ for all $u\ge u_0$. For every $v\in E_+$ this gives $v\le u_0+v\le f_0(u_0+v)a$. Hence $E_+\subseteq I_a$, and since the cone is generating, $a$ is an order unit, a contradiction.
\end{proof}

These constructions lead to the following characterisation.

\begin{theorem}\label{thm:IL}
Let $E$ be an Archimedean ordered vector space with generating cone. The following are equivalent:
\begin{enumerate}[label=\textup{(\alph*)}]
\item $E$ has an order unit $u$, and $\|a_\gamma\|_u\to 0$ for every net $a_\gamma\downarrow 0$ in $E$;
\item $\othree$-convergence of nets in $E$ is topological;
\item $\othree$-convergence of nets in $E$ satisfies \IL;
\item $d$-$\othree$-convergence of nets is topological in every $E$-valued vector metric space;
\item $d$-$\othree$-convergence of nets satisfies \IL\ in every $E$-valued vector metric space.
\end{enumerate}
If they hold, then $\othree$-convergence of nets in $E$ is convergence in the norm $\|\cdot\|_u$, and $d$-$\othree$-convergence is convergence for the metric $\|d(\cdot,\cdot)\|_u$.
\end{theorem}

\begin{proof}
(a)$\Rightarrow$(b),(d). If $x_\lambda\ocv x$ with dominating net $(a_\gamma)$, then for every $\gamma$ eventually $\|x_\lambda-x\|_u\le\|a_\gamma\|_u$, and $\|a_\gamma\|_u\to 0$ by (a); so $\|x_\lambda-x\|_u\to 0$. Conversely, if $\|x_\lambda-x\|_u\to 0$, then for every $n\in\N$ eventually $\pm(x_\lambda-x)\le\frac1nu$, and $\frac1nu\downarrow 0$ because $E$ is Archimedean; so $x_\lambda\ocv x$. Thus $\othree$-convergence in $E$ is norm convergence. Applied to the nets $(d(x_\lambda,x))$, this shows that $d$-$\othree$-convergence is convergence for $\|d(\cdot,\cdot)\|_u$, which is a metric because $\|\cdot\|_u$ is monotone on $E_+$.

(b)$\Rightarrow$(c) and (d)$\Rightarrow$(e) hold because convergence of nets in a topological space satisfies \IL.

(c)$\Rightarrow$(a) and (e)$\Rightarrow$(a). Each of (c) and (e) implies \IL$^0_E$: for (c) this is a special case, and for (e) it is Proposition~\ref{prop:transfer}. So $E$ has an order unit $u$ by Proposition~\ref{prop:nounit}. The cone is normal for $\|\cdot\|_u$, so this norm is order continuous by Proposition~\ref{prop:nonsigma}.
\end{proof}

If $E$ is an ordered Banach space with normal cone and an order unit $u$, then its norm is equivalent to $\|\cdot\|_u$ by Baire's theorem, so that (a) holds if and only if the given norm is order continuous. Among Archimedean vector lattices, only the finite-dimensional ones satisfy the conditions of Theorem~\ref{thm:IL}.

\begin{corollary}\label{cor:VL}
An Archimedean vector lattice $E$ satisfies the conditions of Theorem~\ref{thm:IL} if and only if $\dim E<\infty$.
\end{corollary}

\begin{proof}
If $\dim E<\infty$, then $E$ is isomorphic to some $\R^n$ with the coordinatewise order \cite{LZ71}, and (a) holds with $u=(1,\dots,1)$. Conversely, let $E$ be infinite-dimensional with an order unit $u$; we show that $\|\cdot\|_u$ is not order continuous. By the representation theorem of Yosida \cite{LZ71}, we may assume that $E$ is a vector sublattice of $C(K)$ for some compact Hausdorff space $K$, that $u=\mathbf 1$, and that $E$ separates the points of $K$. Since $E$ is infinite-dimensional, $K$ is infinite and has a point $t$ that is not isolated. The set $Z=\{z\in E_+:z(t)\ge 1\}$ is directed downwards, because $z\wedge z'\in Z$ for $z,z'\in Z$, and we regard it as a decreasing net. Let $w\in E$ be a lower bound of $Z$, and let $s\in K$ with $s\ne t$. Since $E$ separates the points of $K$ and contains $\mathbf 1$, there is $g\in E$ with $g(t)=1$ and $g(s)=0$; then $g^+\in Z$ and $w(s)\le g^+(s)=0$. So $w\le 0$ on $K\setminus\{t\}$, and by continuity also $w(t)\le 0$. Hence the net decreases to $0$, although $\|z\|_u\ge z(t)\ge 1$ for all $z\in Z$.
\end{proof}

We comment on the relation to the literature and on the assumptions.

\begin{remark}\label{rem:DEM}
\begin{enumerate}[label=(\alph*)]
\item By \cite[Theorem~7.8]{OTvdW}, a net convergence structure is topological if and only if it satisfies the iterated limit axiom, so (b)$\Leftrightarrow$(c) and (d)$\Leftrightarrow$(e) are instances of a general fact. For Archimedean vector lattices, the equivalence of (b) and $\dim E<\infty$ is \cite[Theorem~1]{DEM}; see also \cite[Corollary~10.11]{OTvdW}. The new points are the characterisation by condition (a), which needs no lattice structure and has infinite-dimensional examples, and the explicit failing iterated limits of Propositions~\ref{prop:nonsigma} and \ref{prop:nounit}, on which Section~\ref{sec:size} is based.
\item The Archimedean property cannot be omitted in Corollary~\ref{cor:VL}: in a totally ordered vector space, $\othree$-convergence of nets is convergence in the order topology, whatever the dimension. This topology is not linear if $\dim E\ge 2$. By \cite[Theorem~10.10]{OTvdW}, order convergence in a vector lattice comes from a linear topology if and only if the lattice is Archimedean and finite-dimensional.
\end{enumerate}
\end{remark}

Spin factors satisfy the conditions of Theorem~\ref{thm:IL} in every dimension.

\begin{example}\label{ex:spin}
\begin{enumerate}[label=(\alph*)]
\item Let $V=\R\oplus H$ with the Lorentz cone $\{(a,h):a\ge\|h\|\}$ and the order unit $u=(1,0)$, where $H$ is a real Hilbert space of any dimension $\ge 2$ \cite{HOS84}. The space $V$ is not a vector lattice, and $\|(a,h)\|_u=|a|+\|h\|$. This norm is order continuous: if $z_\gamma=(a_\gamma,h_\gamma)\downarrow 0$ is a net, then $(a_\gamma)$ decreases to some $a\ge 0$, and $\|h_\gamma-h_{\gamma'}\|\le a_\gamma-a_{\gamma'}$ for $\gamma\le\gamma'$. So $(h_\gamma)$ is a Cauchy net, $z_\gamma\to z$ in norm for some $z\in V$, $0\le z\le z_\gamma$ for all $\gamma$, and hence $z=0$; compare the sequential argument in \cite[Example~5.7]{DC}. By Theorem~\ref{thm:IL}, $\othree$-convergence of nets in $V$ is norm convergence and \IL\ holds, although $V$ may be infinite-dimensional. The argument uses only that $H$ is complete, so $H$ can be replaced by any real Banach space.
\item Every finite-dimensional space with closed generating cone satisfies the conditions as well. An interior point $u$ of the cone is an order unit, and a net $a_\gamma\downarrow 0$ eventually lies in a compact order interval, in which every cluster point $z$ satisfies $0\le z\le a_\gamma$ for all $\gamma$, so that $z=0$; see also \cite[Theorem~5.2]{VC}.
\end{enumerate}
\end{example}

\section{The size of the outer index set}\label{sec:size}

If the norm of a Banach lattice is not order continuous, then \IL\ fails with outer index set $\N$ by Proposition~\ref{prop:nonsigma}. For order continuous norms the outer index set has to be larger, and its size is measured by the following cardinal.

\begin{definition}\label{def:bE}
Let $E$ be an ordered vector space with generating cone and without order unit. We denote by $\fb(E)$ the least cardinality of a subset of $E_+$ that is not contained in $I_u$ for any $u\in E_+$.
\end{definition}

Such subsets exist, since $E_+$ is one of them, and $\fb(E)$ is an infinite cardinal, since $x_1,\dots,x_n\in I_{x_1+\dots+x_n}$ for $x_1,\dots,x_n\in E_+$. For example, $\fb(\R^{\N})=\fb$, because a subset of $\R^{\N}_+$ is contained in a principal ideal if and only if it is $\le^*$-bounded: if $f\le\lambda u$, then $f\le^*g$ for $g(k)=ku(k)$, and if $f\le^*g$, then $f\in I_v$ for $v(k)=|g(k)|+1$.

\begin{theorem}\label{thm:size}
Let $E$ be an ordered Banach space with generating cone and order continuous norm, and suppose that $E$ has no order unit. Then $\fb(E)\ge\aleph_1$, \IL$^0_E$ holds for every shape with $|D|<\fb(E)$, and it fails for the shape $D=\fb(E)$ (as an ordinal), $N_\alpha=\N$.
\end{theorem}

\begin{proof}
If $x_1,x_2,\dots\in E_+$, then all $x_n$ belong to $I_v$ for the norm convergent series $v=\sum_n2^{-n}(1+\|x_n\|)^{-1}x_n$. So $\fb(E)\ge\aleph_1$.

Let $|D|<\fb(E)$, and let $h_{m,n}\ocv 0$ in $n\in N_m$ for every $m\in D$, with dominating net $(a^m_\gamma)_\gamma$. Since the norm is order continuous, there are $\gamma^m_1\le\gamma^m_2\le\cdots$ with $\|a^m_{\gamma^m_k}\|\le 4^{-k}$. The series $u_m=\sum_k2^ka^m_{\gamma^m_k}$ converges in norm, and $a^m_{\gamma^m_k}\le 2^{-k}u_m$ for all $k$. As $|D|<\fb(E)$, there are $v\in E_+$ and $\lambda_m\ge 0$ with $u_m\le\lambda_mv$ for all $m\in D$. Let $j\in\N$. For every $m\in D$ choose $k$ with $2^{-k}\lambda_m\le 1/j$, and then $f_j(m)\in N_m$ with $h_{m,n}\le a^m_{\gamma^m_k}$ for all $n\ge f_j(m)$. Then $h_{m,f(m)}\le\frac1jv$ for all $m\in D$ and all $f\ge f_j$. Since $\frac1jv\downarrow 0$, the diagonal net is $\othree$-null.

For the last statement let $\kappa=\fb(E)$, and let $\{x_\alpha:\alpha<\kappa\}\subseteq E_+$ be contained in no principal ideal. By recursion choose $y_\alpha\in E_+$ such that $I_{y_\alpha}$ contains $x_\alpha$ and all $y_\beta$ with $\beta<\alpha$; this is possible because these are fewer than $\kappa$ elements. Put $h_{\alpha,n}=\frac1ny_\alpha$, so that $h_{\alpha,n}\downarrow_n0$. If the diagonal net were $\othree$-null, there would be $a\in E_+$ and $(\alpha_0,f_0)$ with $y_\alpha\le f_0(\alpha)a$, hence $y_\alpha\in I_a$, for all $\alpha\ge\alpha_0$. For every $\beta<\kappa$ and $\alpha=\max\{\alpha_0,\beta\}$ we would obtain $x_\beta\in I_{y_\beta}\subseteq I_{y_\alpha}\subseteq I_a$, which contradicts the choice of the $x_\beta$.
\end{proof}

By Proposition~\ref{prop:transfer}, $\fb(E)$ is therefore also the least cardinality of the outer index set of a failing iterated limit for $d$-$\othree$-convergence in $E$-valued vector metric spaces and, if $E$ is a Banach lattice, for $\othree$-convergence in $E$. For countable outer index sets we obtain a characterisation of order continuity.

\begin{corollary}\label{cor:countable}
Let $E$ be an ordered Banach space with normal cone. Then \IL$^0_E$ holds for every shape with countable outer index set if and only if the norm of $E$ is order continuous.
\end{corollary}

\begin{proof}
If the norm is not order continuous, use Proposition~\ref{prop:nonsigma}. If it is order continuous and $D$ is countable, then the elements $u_m$, $m\in D$, in the proof of Theorem~\ref{thm:size} lie in a common principal ideal, whether or not $E$ has an order unit, and the argument given there shows that the diagonal net is $\othree$-null.
\end{proof}

To compute $\fb(E)$ for Banach lattices we need three facts on sequences. The third one is a well-known reformulation of Bartoszy\'nski's characterisation of $\addN$ by slaloms \cite{Bar84}, \cite[Theorem~2.3.9]{BJ95}, and we include the short argument.

\begin{lemma}\label{lem:null}
\begin{enumerate}[label=\textup{(\roman*)}]
\item There is a family $(\psi_\alpha)_{\alpha<\fb}$ in $\ell^1_+$ such that no null sequence $c$ satisfies $\psi_\alpha\le^*c$ for all $\alpha<\fb$.
\item If $\mathcal A\subseteq(c_0)_+$ and $|\mathcal A|<\fb$, then there is a null sequence $g$ with $\psi\le^*g$ for all $\psi\in\mathcal A$.
\item The cardinal $\addN$ is the least cardinality of a set $\mathcal A\subseteq\ell^1_+$ for which there is no $g\in\ell^1_+$ with $\psi\le^*g$ for all $\psi\in\mathcal A$.
\end{enumerate}
\end{lemma}

\begin{proof}
(i) Let $\{g_\alpha:\alpha<\fb\}\subseteq\N^{\N}$ be $\le^*$-unbounded, and put $\varphi_\alpha(j)=j+\max_{i\le j}g_\alpha(i)$, so that $\varphi_\alpha$ is strictly increasing and $g_\alpha\le\varphi_\alpha$. Let $\psi_\alpha(k)=j^{-2}$ if $k=\varphi_\alpha(j)$, and $\psi_\alpha(k)=0$ if $k$ is not a value of $\varphi_\alpha$. Suppose that $c$ is a null sequence with $\psi_\alpha\le^*c$ for all $\alpha$, and let $G(j)=\min\{N:c(k)<j^{-2}\text{ for all }k\ge N\}$. For every $\alpha$ and all large $j$ we have $c(\varphi_\alpha(j))\ge j^{-2}$, hence $\varphi_\alpha(j)<G(j)$. So $g_\alpha\le\varphi_\alpha\le^*G$ for all $\alpha$, a contradiction.

(ii) For $\psi\in\mathcal A$ let $\phi_\psi(j)=\min\{N:\psi(k)<1/j\text{ for all }k\ge N\}$. Since $|\mathcal A|<\fb$, there is a strictly increasing $G\in\N^{\N}$ with $\phi_\psi\le^*G$ for all $\psi\in\mathcal A$. Put $g(k)=1/j$ for $G(j)\le k<G(j+1)$ and $g(k)=1$ for $k<G(1)$; then $g$ is null. If $\phi_\psi(j)\le G(j)$ for all $j\ge J$, and $k\ge G(J)$, choose $j\ge J$ with $G(j)\le k<G(j+1)$. Then $k\ge\phi_\psi(j)$, so $\psi(k)<1/j=g(k)$.

(iii) Let $\kappa$ be the least cardinality of a set $\mathcal A$ as described. To show that $\kappa\le\addN$, let $\mathcal Z$ be a family of fewer than $\kappa$ null sets, and let $J_1,J_2,\dots$ be an enumeration of the nonempty bounded open intervals with rational end points. For $Z\in\mathcal Z$ and $m\in\N$ cover $Z$ by countably many intervals $J_i$ of total length less than $2^{-m}$, and let $M_Z$ be the set of all indices that occur in these covers. Then $\sum_{i\in M_Z}|J_i|<\infty$, and every point of $Z$ lies in $J_i$ for infinitely many $i\in M_Z$, because the intervals in the $m$th cover are shorter than $2^{-m}$. Put $\psi_Z(i)=|J_i|$ for $i\in M_Z$ and $\psi_Z(i)=0$ otherwise. By the choice of $\kappa$ there is $g\in\ell^1_+$ with $\psi_Z\le^*g$ for all $Z\in\mathcal Z$. Let $M=\{i:|J_i|\le g(i)\}$. Then $\sum_{i\in M}|J_i|<\infty$, and $M_Z\setminus M$ is finite for every $Z\in\mathcal Z$. So every point of $\bigcup\mathcal Z$ lies in $J_i$ for infinitely many $i\in M$, and $\bigcup\mathcal Z$ is a null set.

To show that $\addN\le\kappa$, let $\mathcal A\subseteq\ell^1_+$ with $|\mathcal A|<\addN$. Since $\addN\le\fb$, there are $n_1<n_2<\cdots$ such that, for every $\psi\in\mathcal A$, $\sum_{k\ge n_j}\psi(k)<4^{-j}$ for all but finitely many $j$. Let $L_j=\{n_j,\dots,n_{j+1}-1\}$, and let $Q_j$ be the countable set of all $q\colon L_j\to\mathbb Q\cap[0,\infty)$ with $\sum_{k\in L_j}q(k)<4^{-j}$. For every $\psi\in\mathcal A$ and all but finitely many $j$ there is $q^\psi_j\in Q_j$ with $\psi\le q^\psi_j$ on $L_j$; for the remaining $j$ put $q^\psi_j=0$. By Bartoszy\'nski's characterisation there are finite sets $S_j\subseteq Q_j$ with $|S_j|\le 2^j$ such that, for every $\psi\in\mathcal A$, $q^\psi_j\in S_j$ for all but finitely many $j$. Put $g=\sum_{q\in S_j}q$ on $L_j$ and $g(k)=0$ for $k<n_1$. Then $\sum_{k\in L_j}g(k)\le 2^{-j}$, so that $g\in\ell^1_+$, and $\psi\le^*g$ for all $\psi\in\mathcal A$.
\end{proof}

We can now determine $\fb(E)$ for the classical spaces. Recall that $v\in E_+$ is a \emph{weak unit} of a vector lattice $E$ if $v\wedge|x|=0$ implies $x=0$.

\begin{theorem}\label{thm:values}
Let $E$ be an infinite-dimensional Banach lattice with order continuous norm. Then $E$ has no order unit, and the following hold.
\begin{enumerate}[label=\textup{(\roman*)}]
\item $\aleph_1\le\fb(E)\le\fb$, and $\fb(c_0)=\fb$.
\item If $E$ is separable, then $\addN\le\fb(E)$. Moreover, $\fb(\ell^p)=\fb(L^p[0,1])=\addN$ for $1\le p<\infty$.
\item If $E$ has no weak unit, then $\fb(E)=\aleph_1$.
\end{enumerate}
\end{theorem}

\begin{proof}
Since $E$ is infinite-dimensional, it contains a disjoint sequence $(u_k)$ in $E_+$ with $\|u_k\|=1$ for all $k$ \cite{LZ71}. For $a\in E_+$ let $c_a(k)=\max\{t\ge 0:tu_k\le a\}$; the maximum exists because $E_+$ is closed and $t\le\|a\|$ whenever $tu_k\le a$. The elements $c_a(k)u_k$ are disjoint and bounded by $a$, so $c_a(k)=\|c_a(k)u_k\|\to 0$ by Lemma~\ref{lem:disjoint}. Let $\psi$ be a sequence in $[0,\infty)$ for which the series $f_\psi=\sum_k\psi(k)u_k$ converges in norm. If $f_\psi\le\lambda a$ with $\lambda>0$, then $\psi(k)u_k\le\lambda a$ for all $k$, and therefore
\begin{equation}\label{eq:coeff}
f_\psi\in I_a\quad\text{implies}\quad\psi\le\lambda c_a\ \text{ for some }\lambda>0.
\end{equation}

(i) Let $(\psi_\alpha)_{\alpha<\fb}$ be as in Lemma~\ref{lem:null}(i). If all $f_{\psi_\alpha}$ belonged to one principal ideal $I_a$, then for every $\alpha$ there would be $\lambda_\alpha$ with $\psi_\alpha\le\lambda_\alpha c_a$, and hence $\psi_\alpha\le^*\sqrt{c_a}$ because $c_a(k)\to 0$. This contradicts Lemma~\ref{lem:null}(i), since $\sqrt{c_a}$ is a null sequence. So $E$ has no order unit, and $\fb(E)\le\fb$; by Theorem~\ref{thm:size}, $\fb(E)\ge\aleph_1$. If $\mathcal A\subseteq(c_0)_+$ has fewer than $\fb$ elements and $g$ is as in Lemma~\ref{lem:null}(ii), then $\mathcal A\subseteq I_v$ for $v(k)=g(k)+\frac1k$. Hence $\fb(c_0)=\fb$.

(ii) We first show that $\fb(\ell^1)=\addN$. By Lemma~\ref{lem:null}(iii), it suffices to see that a set $\mathcal A\subseteq\ell^1_+$ is contained in a principal ideal of $\ell^1$ if and only if there is $g\in\ell^1_+$ with $\psi\le^*g$ for all $\psi\in\mathcal A$. If $\psi\in I_v$ for all $\psi\in\mathcal A$, choose $r_k\to\infty$ with $\sum_kr_kv(k)<\infty$ and put $g(k)=r_kv(k)$. Conversely, if $\psi\le^*g$, then $\psi\in I_v$ for $v(k)=g(k)+2^{-k}$. The map $(x(k))\mapsto(x(k)^p)$ is a bijection of $\ell^p_+$ onto $\ell^1_+$, and a set is contained in a principal ideal of $\ell^p$ if and only if its image is contained in a principal ideal of $\ell^1$. So $\fb(\ell^p)=\addN$ for $1\le p<\infty$.

Let $E$ be separable, and let $\{s_i:i\in\N\}$ be a dense subset of $E_+\setminus\{0\}$. For $x\in E_+$ put $r_0=x$ and choose recursively $i_1,i_2,\dots$ with $\|r_{n-1}-s_{i_n}\|\le 2^{-n}$, where $r_n=|r_{n-1}-s_{i_n}|$. Then $r_{n-1}\le s_{i_n}+r_n$ and $\|r_n\|\le 2^{-n}$, so that $\sum_n\|s_{i_n}\|<\infty$ and $x\le\sum_ns_{i_n}$. Let $\psi_x(i)=\|s_i\|\,|\{n:i_n=i\}|$; then $\psi_x\in\ell^1_+$ and $x\le\sum_i\psi_x(i)\|s_i\|^{-1}s_i$. If $\mathcal A\subseteq E_+$ has fewer than $\addN=\fb(\ell^1)$ elements, then there is $g\in\ell^1_+$ with $\psi_x\in I_g$ for all $x\in\mathcal A$, and hence $\mathcal A\subseteq I_v$ for $v=\sum_ig(i)\|s_i\|^{-1}s_i\in E_+$. So $\fb(E)\ge\addN$.

Finally, let $E=L^p[0,1]$ with $1\le p<\infty$, and let $\mathcal A\subseteq\ell^p_+$ be a set of cardinality $\fb(\ell^p)$ that is contained in no principal ideal of $\ell^p$. For $\psi\in\mathcal A$ the series $f_\psi$ converges, since $\|\sum_{k=m}^n\psi(k)u_k\|^p=\sum_{k=m}^n\psi(k)^p$. If all $f_\psi$ with $\psi\in\mathcal A$ belonged to one principal ideal $I_a$, then by \eqref{eq:coeff} $\mathcal A$ would be contained in the principal ideal of $\ell^p$ generated by $c_a$, which belongs to $\ell^p$ because $\sum_{k\le n}c_a(k)^p=\|\sum_{k\le n}c_a(k)u_k\|^p\le\|a\|^p$ for all $n$. So $\fb(E)\le\fb(\ell^p)=\addN$, and equality holds because $E$ is separable.

(iii) By Zorn's lemma there is a maximal set of pairwise disjoint elements $v\in E_+$ with $\|v\|=1$. If it were countable, say $\{v_1,v_2,\dots\}$, then $\sum_n2^{-n}v_n$ would be a weak unit. So there are pairwise disjoint $v_\alpha\in E_+$, $\alpha<\omega_1$, with $\|v_\alpha\|=1$. If all $v_\alpha$ belonged to one principal ideal $I_a$, then some $n\in\N$ would satisfy $v_\alpha\le na$ for infinitely many $\alpha$, which contradicts Lemma~\ref{lem:disjoint}. Hence $\fb(E)\le\aleph_1$.
\end{proof}

Part (iii) applies to $c_0(\Gamma)$ and $\ell^p(\Gamma)$, $1\le p<\infty$, for uncountable $\Gamma$, since every element of these spaces has countable support.

\begin{remark}\label{rem:RN}
Since $\addN<\fb$ is consistent, a failing iterated limit in $\ell^p$ may need fewer outer indices than one in $c_0$. The first part of the proof of Theorem~\ref{thm:size} uses only that every net $a_\gamma\downarrow 0$ is relatively uniformly null, that is, that there are $u\in E_+$ and $\gamma_1\le\gamma_2\le\cdots$ with $a_{\gamma_k}\le 2^{-k}u$. This also holds in $\R^{\N}$, where one chooses $\gamma_k$ with $a_{\gamma_k}(i)\le 4^{-k}$ for $i\le k$. So the least cardinality of the outer index set of a failing iterated limit in $\R^{\N}$ is $\fb$. For sequences, in contrast, \SDP\ holds in $\R^A$ whenever $|A|<\fb$ \cite[Remark~2.2(ii)]{HvM15}, \cite[Corollary~6.3]{DC}.
\end{remark}

\section{Completions by Cauchy nets}\label{sec:completion}

We now turn to completions with respect to Cauchy nets.

\begin{definition}\label{def:netcompl}
Let $(X,d)$ be an $E$-valued vector metric space. A net $(x_\lambda)$ in $X$ is \emph{$\othree$-Cauchy} if there is a net $a_\gamma\downarrow 0$ in $E$ such that for every $\gamma$ there is $\lambda_\gamma$ with $d(x_\lambda,x_\mu)\le a_\gamma$ for all $\lambda,\mu\ge\lambda_\gamma$. The space $X$ is \emph{$\othree$-complete} if every $\othree$-Cauchy net in $X$ converges in $d$-$\othree$. A \emph{net completion} of $X$ is an $\othree$-complete $E$-valued vector metric space $Y$ with an isometric map $\iota\colon X\to Y$ such that every point of $Y$ is the $d$-$\othree$-limit of a net in $\iota(X)$.
\end{definition}

The following property allows us to pass from nets to sequences.

\begin{definition}\label{def:CIP}
The space $E$ has the \emph{countable infimum property} \CIP\ if for every net $a_\gamma\downarrow 0$ there are $\gamma_1\le\gamma_2\le\cdots$ with $a_{\gamma_k}\downarrow 0$.
\end{definition}

In vector lattices, \CIP\ is equivalent to the countable sup property, which is called order separability in \cite[Definition~23.1(iii)]{LZ71}. By \cite[Theorem~29.3]{LZ71}, an Archimedean vector lattice has this property if and only if every order bounded set of nonzero, pairwise disjoint positive elements is countable. Many spaces have \CIP.

\begin{lemma}\label{lem:CIP}
\begin{enumerate}[label=\textup{(\roman*)}]
\item Every ordered Banach space with order continuous norm has \CIP.
\item $\R^A$ for countable $A$ and $L^0(\mu)$ for $\sigma$-finite $\mu$ have \CIP.
\item $\R^A$ fails \CIP\ for uncountable $A$.
\end{enumerate}
\end{lemma}

\begin{proof}
(i) Choose increasing $\gamma_k$ with $\|a_{\gamma_k}\|\le 2^{-k}$; a lower bound $h$ satisfies $h\le a_{\gamma_k}\to 0$, so $h\le 0$. (ii) In $\R^{\N}$ choose increasing $\gamma_k$ with $a_{\gamma_k}(i)\le 1/k$ for $i\le k$; finite sets $A$ are covered by (i). In $L^0(\mu)$ let $P$ be an equivalent probability and $\phi(\gamma)=\int\arctan a_\gamma\,dP$, a decreasing net of reals; choose increasing $\gamma_k$ with $\phi(\gamma_k)\to\inf_\gamma\phi(\gamma)$ and let $b=\inf_ka_{\gamma_k}$. Let $\gamma$ be arbitrary, and choose an increasing sequence $\gamma'_k\ge\gamma_k,\gamma$. Then $0\le\arctan a_{\gamma_k}-\arctan a_{\gamma'_k}$ has integral tending to $0$, so $\arctan b=\lim_k\arctan a_{\gamma'_k}\le\arctan a_\gamma$ almost everywhere. Hence $b$ is a lower bound of $(a_\gamma)$, and therefore $b=0$. (iii) For finite $F\subseteq A$ the net $a_F=\mathbf 1_{A\setminus F}$ decreases to $0$, but for every sequence $(F_k)$ we have $a_{F_k}=1$ at the points outside the countable set $\bigcup_kF_k$.
\end{proof}

Under \CIP, convergence and completeness for nets and for sequences are related as follows.

\begin{lemma}\label{lem:seq-net}
Let $E$ have \CIP\ and let $(X,d)$ be an $E$-valued vector metric space.
\begin{enumerate}[label=\textup{(\roman*)}]
\item If $x_\lambda\to y$ in $d$-$\othree$, then there are $\lambda_1\le\lambda_2\le\cdots$ such that $x_{\lambda_k}\to y$ in the sequential sense.
\item A sequence converges in $d$-$\othree$ if and only if it converges in the sequential sense.
\item The space $X$ is $\othree$-complete if and only if it is sequentially complete.
\end{enumerate}
\end{lemma}

\begin{proof}
(i) Let $(a_\gamma)$ be a dominating net, choose $\gamma_k$ by \CIP\ and an increasing sequence $\lambda_k\ge\lambda_{\gamma_k}$; then $d(x_{\lambda_k},y)\le a_{\gamma_k}\downarrow 0$.

(ii) The sequential sense implies $d$-$\othree$. Conversely, let $x_n\to y$ in $d$-$\othree$ with dominating net $(a_\gamma)$. Choose $\gamma_k$ by \CIP\ and $N_1<N_2<\cdots$ with $d(x_n,y)\le a_{\gamma_k}$ for $n\ge N_k$. Put $b_n=a_{\gamma_k}$ for $N_k\le n<N_{k+1}$ and $b_n=a_{\gamma_1}+\sum_{m<N_1}d(x_m,y)$ for $n<N_1$; then $b_n\downarrow 0$ and $d(x_n,y)\le b_n$ for all $n$.

(iii) A Cauchy sequence is an $\othree$-Cauchy net, so $\othree$-completeness and (ii) give sequential completeness. Conversely, let $X$ be sequentially complete and $(x_\lambda)$ $\othree$-Cauchy with net $(a_\gamma)$ as in Definition~\ref{def:netcompl}. By \CIP\ choose $\gamma_k$ with $a_{\gamma_k}\downarrow 0$, and an increasing sequence $\lambda_k\ge\lambda_{\gamma_k}$. Then $d(x_{\lambda_k},x_{\lambda_j})\le a_{\gamma_k}$ for $j\ge k$, so $(x_{\lambda_k})$ is a Cauchy sequence and converges to some $\xi$, $d(x_{\lambda_k},\xi)\le b_k\downarrow 0$. Fix $\gamma$ and choose an increasing sequence $\lambda'_k\ge\lambda_k,\lambda_\gamma$. Then $d(x_{\lambda'_k},\xi)\le a_{\gamma_k}+b_k$. For $\lambda\ge\lambda_\gamma$ and all $k$,
\[
d(x_\lambda,\xi)\le d(x_\lambda,x_{\lambda'_k})+d(x_{\lambda'_k},\xi)\le a_\gamma+a_{\gamma_k}+b_k,
\]
and since $a_{\gamma_k}+b_k\downarrow 0$, $d(x_\lambda,\xi)\le a_\gamma$. Hence $x_\lambda\to\xi$ in $d$-$\othree$.
\end{proof}

This gives a sufficient condition for the existence of net completions.

\begin{theorem}\label{thm:completion}
Let $E$ be Archimedean with \SOC, \SDP\ and \CIP. Then every $E$-valued vector metric space $X$ has a net completion. It is unique up to isometry, and it is the sequential completion of $X$.
\end{theorem}

\begin{proof}
We may assume that $E\ne\{0\}$. By \cite[Theorem~4.8]{DC}, $X$ has a sequential completion $\hat X$. It is $\othree$-complete by Lemma~\ref{lem:seq-net}(iii), and every point of $\hat X$ is the limit of a sequence, hence of a net, in the image of $X$. So $\hat X$ is a net completion. If $Y$ is any net completion of $X$, then $Y$ is sequentially complete by Lemma~\ref{lem:seq-net}(iii), and every point of $Y$ is the limit of a sequence in the image of $X$ by Lemma~\ref{lem:seq-net}(i). So $Y$ is a sequential completion of $X$ and is isometric to $\hat X$ \cite[Theorem~4.2]{DC}.
\end{proof}

The theorem applies to the following classical spaces.

\begin{corollary}\label{cor:examples}
Net completions exist, and coincide with sequential completions, for vector metrics with values in
\begin{enumerate}[label=\textup{(\roman*)}]
\item ordered Banach spaces with normal cone and order continuous norm, for instance $L^p(\mu)$ and $\ell^p$ $(1\le p<\infty)$, $c_0(\Gamma)$, spin factors and finite-dimensional spaces with closed cone;
\item $\R^{\N}$, and $L^0(\mu)$ for $\sigma$-finite $\mu$.
\end{enumerate}
\end{corollary}

\begin{proof}
Property \CIP\ holds by Lemma~\ref{lem:CIP}. Properties \SOC\ and \SDP\ hold by \cite[Theorem~5.1]{DC} in (i), since order continuity implies $\sigma$-order continuity, and by \cite[Proposition~3.5, Corollary~6.3, Proposition~6.5]{DC} in (ii).
\end{proof}

For vector lattices, the conditions of Theorem~\ref{thm:completion} are also necessary.

\begin{theorem}\label{thm:nec}
For an Archimedean vector lattice $E$ the following are equivalent:
\begin{enumerate}[label=\textup{(\alph*)}]
\item every $E$-valued vector metric space has a net completion;
\item $E$ is Dedekind complete and has \SDP\ and \CIP.
\end{enumerate}
\end{theorem}

\begin{proof}
(b)$\Rightarrow$(a) is Theorem~\ref{thm:completion}, since Dedekind complete vector lattices have \SOC. Assume (a); we identify every space with its image in a net completion.

\emph{Dedekind completeness.} Let $(x_\alpha)$ be an increasing net in $E$ whose set $U$ of upper bounds is nonempty. Then $u-x_\alpha\downarrow 0$ over all pairs $(u,\alpha)$ with $u\in U$, where $U$ is directed downwards: if $w\le u-x_\alpha$ for all $u\in U$ and all $\alpha$, then also $w^+\le u-x_\alpha$, so $u-w^+\in U$ for all $u\in U$; by induction $u-nw^+\in U$, that is, $nw^+\le u-x_\alpha$ for all $n$, and $w^+=0$ since $E$ is Archimedean. For $\alpha,\alpha'\ge\alpha_0$ and $u\in U$ we have $|x_\alpha-x_{\alpha'}|\le u-x_{\alpha_0}$. So $(x_\alpha)$ is an $\othree$-Cauchy net in $X=E$ with the vector metric $|x-y|$, and it converges to a point $y$ of a net completion of $X$. For $u\in U$ we have
\[
|d(y,u)-(u-x_\alpha)|=|d(y,u)-d(x_\alpha,u)|\le d(x_\alpha,y).
\]
Thus the decreasing net $(u-x_\alpha)_\alpha$ $\othree$-converges to $d(y,u)$ in $E$, which is therefore its infimum, and $\sup_\alpha x_\alpha=u-d(y,u)$ exists. Hence $E$ is Dedekind complete.

\emph{Property \CIP.} Suppose that $E$ fails \CIP. By \cite[Theorem~29.3]{LZ71} there are nonzero, pairwise disjoint elements $v_\alpha\in E_+$, $\alpha<\omega_1$, with a common upper bound. For finite $F\subseteq\omega_1$ let $a_F=\sup_{\alpha\notin F}v_\alpha$. The net $(a_F)$, indexed by the finite subsets of $\omega_1$ ordered by inclusion, decreases. If $0\le w\le a_F$ for all $F$, then $w\wedge v_\alpha\le a_{\{\alpha\}}\wedge v_\alpha=\sup_{\beta\ne\alpha}(v_\beta\wedge v_\alpha)=0$ for all $\alpha$, and $w=w\wedge a_\emptyset=\sup_\alpha(w\wedge v_\alpha)=0$. So $a_F\downarrow 0$.

Let $X$ be the set of all pairs $(F,G)$ of finite subsets of $\omega_1$. We define a vector metric on $X$ by $d((F,G),(F,G'))=(|F|+1)(a_G+a_{G'})$ for $G\ne G'$ and
\[
d((F,G),(F',G'))=(|F|+1)a_G+a_F+a_{F'}+(|F'|+1)a_{G'}\qquad(F\ne F').
\]
This is the path metric of a tree in which $(F,G)$ is joined to a vertex $q_F$ by an edge of length $(|F|+1)a_G$, and all $q_F$ are joined to a common vertex by edges of length $a_F$; note that $a_F\ne 0$ for all $F$. Suppose that $X$ has a net completion $Y$. For fixed $F$ the net $((F,G))_G$ is $\othree$-Cauchy; let $y_F\in Y$ be its limit. Passing to limits in $G$ and $G'$ we get $d(y_F,y_{F'})=a_F+a_{F'}$ for $F\ne F'$, so $(y_F)_F$ is $\othree$-Cauchy; let $y\in Y$ be its limit. Then $d((F,G),y)=(|F|+1)a_G+a_F$ for all $(F,G)\in X$. Since $Y$ is a net completion, there is a net $((F_\lambda,G_\lambda))_\lambda$ in $X$ that converges to $y$. So there is a net $b_\delta\downarrow 0$ such that, for every $\delta$, eventually $(|F_\lambda|+1)a_{G_\lambda}+a_{F_\lambda}\le b_\delta$. Fix $\delta_0$, put $b=b_{\delta_0}$, and choose $\lambda_0$ with $(|F_\lambda|+1)a_{G_\lambda}\le b$ for all $\lambda\ge\lambda_0$.

The cardinalities $|F_\lambda|$, $\lambda\ge\lambda_0$, are unbounded. Otherwise there is $n$ with $|F_\lambda|<n$ for all $\lambda\ge\lambda_0$. Choose $n$ distinct ordinals $\alpha_1,\dots,\alpha_n<\omega_1$. For every $\delta$ there is $\lambda\ge\lambda_0$ with $a_{F_\lambda}\le b_\delta$, and some $\alpha_i\notin F_\lambda$, so that $v_{\alpha_i}\le a_{F_\lambda}\le b_\delta$. One index $i$ occurs for a cofinal set of $\delta$, so $v_{\alpha_i}\le b_\delta$ for all $\delta$, and $v_{\alpha_i}\le 0$, a contradiction.

So for every $n\in\N$ there is $\lambda_n\ge\lambda_0$ with $|F_{\lambda_n}|\ge n$, and hence $na_{G_{\lambda_n}}\le b$. Choose $\alpha<\omega_1$ outside the countable set $\bigcup_nG_{\lambda_n}$. Then $nv_\alpha\le na_{G_{\lambda_n}}\le b$ for all $n$, and $v_\alpha\le 0$ since $E$ is Archimedean, a contradiction. Hence $E$ has \CIP.

\emph{Property \SDP.} Since $E$ has \CIP, parts (i) and (iii) of Lemma~\ref{lem:seq-net} show that every net completion is a sequential completion. So all $E$-valued vector metric spaces have sequential completions. For $E\ne\{0\}$ it follows from \cite[Theorem~4.8]{DC} that $E$ has \SDP, and for $E=\{0\}$ there is nothing to prove.
\end{proof}

We specialise to Banach lattices and to spaces of functions.

\begin{corollary}\label{cor:BLcompl}
\begin{enumerate}[label=\textup{(\roman*)}]
\item Let $E$ be a Banach lattice. Every $E$-valued vector metric space has a net completion if and only if the norm of $E$ is order continuous.
\item Let $A$ be a set. Every $\R^A$-valued vector metric space has a net completion if and only if $A$ is countable.
\end{enumerate}
\end{corollary}

\begin{proof}
(i) Sufficiency is contained in Corollary~\ref{cor:examples}. Conversely, if every $E$-valued vector metric space has a net completion, then $E$ is Dedekind complete and has \SDP\ by Theorem~\ref{thm:nec}. By \cite[Corollary~5.2]{DC}, \SDP\ implies that the norm is $\sigma$-order continuous, and for Dedekind complete Banach lattices this implies order continuity \cite[Theorem~2.4.2]{MN91}.

(ii) The space $\R^A$ is Dedekind complete. For countable $A$ it has \SDP\ \cite[Corollary~6.3]{DC} and \CIP\ by Lemma~\ref{lem:CIP}(ii), and for uncountable $A$ it fails \CIP\ by Lemma~\ref{lem:CIP}(iii).
\end{proof}

For sequences the corresponding conditions are weaker: sequential completions exist for all $E$-valued vector metric spaces if and only if the norm of the Banach lattice $E$ is $\sigma$-order continuous \cite[Theorem~4.8 and Corollary~5.2]{DC}, and for $E=\R^A$ if and only if $|A|<\fb$ \cite[Corollary~6.3]{DC}. The following space separates the two notions.

\begin{example}\label{ex:Nstar}
Let $\N^*=\beta\N\setminus\N$. The space $\N^*$ is an almost $P$-space, that is, every nonempty $G_\delta$ set has nonempty interior; hence the norm of $C(\N^*)\cong\ell^\infty/c_0$ is $\sigma$-order continuous, and every $C(\N^*)$-valued vector metric space has a sequential completion \cite[Theorem~5.10]{DC}. On the other hand, the indicator functions of disjoint nonempty clopen subsets of $\N^*$ form an order bounded disjoint sequence of norm one, so the norm is not order continuous by Lemma~\ref{lem:disjoint}. By Corollary~\ref{cor:BLcompl}, some $C(\N^*)$-valued vector metric spaces have no net completion.
\end{example}

The failure of net completions is again due to an iterated limit.

\begin{remark}\label{rem:weak}
Definition~\ref{def:netcompl} requires that every point of $Y$ is the limit of a single net in $\iota(X)$. Let $E$ be a Dedekind complete vector lattice, $X$ a nonempty $E$-valued vector metric space and $x_0\in X$. Let $B$ be the set of all maps $f\colon X\to E$ for which $\{|f(z)-d(x_0,z)|:z\in X\}$ is order bounded, with the vector metric $\sup_{z\in X}|f(z)-g(z)|$. Since $\othree$-Cauchy nets in $E$ converge, $B$ is $\othree$-complete, and $x\mapsto d(x,\cdot)$ is an isometric map of $X$ into $B$. So $X$ always has an $\othree$-complete extension in which it is contained in no proper subset that is closed under $\othree$-limits. In the space $X$ constructed in the proof of Theorem~\ref{thm:nec}, the limit $y$ of the points $y_F$ is reached from $X$ by two successive limits, but not by one.
\end{remark}

Table~\ref{tab:summary} summarises the results for the classical spaces.

\begin{table}[ht]
\centering
\small
\caption{Nets in $E$-valued vector metric spaces}\label{tab:summary}
\begin{tabular}{@{}p{0.47\textwidth}ccc@{}}
\toprule
$E$ & \IL\ for nets & net completions & reference\\
\midrule
finite-dimensional, closed generating cone & yes & yes & Ex.~\ref{ex:spin}, Cor.~\ref{cor:examples}\\
spin factors (any dimension) & yes & yes & Ex.~\ref{ex:spin}, Cor.~\ref{cor:examples}\\
$\ell^p$, $L^p$ ($p<\infty$), $c_0(\Gamma)$ (infinite-dimensional) & no & yes & Cor.~\ref{cor:VL}, Cor.~\ref{cor:examples}\\
$\R^{\N}$, $L^0(\mu)$ (infinite-dimensional, $\mu$ $\sigma$-finite) & no & yes & Cor.~\ref{cor:VL}, Cor.~\ref{cor:examples}\\
$\R^A$, $A$ uncountable & no & no & Cor.~\ref{cor:VL}, Cor.~\ref{cor:BLcompl}\\
$\ell^\infty$, $C[0,1]$, $C(\N^*)$ & no & no & Cor.~\ref{cor:VL}, Cor.~\ref{cor:BLcompl}\\
\bottomrule
\end{tabular}
\end{table}

\section{Open problems}\label{sec:open}

The first problem concerns value spaces that are not lattices.

\begin{problem}
Characterise the Archimedean ordered vector spaces $E$ for which every $E$-valued vector metric space has a net completion. By Theorem~\ref{thm:completion}, the properties \SOC, \SDP\ and \CIP\ are sufficient, and by Theorem~\ref{thm:nec} they are necessary if $E$ is a vector lattice. Is \CIP\ necessary in general?
\end{problem}

The second problem asks for further values of $\fb(E)$.

\begin{problem}\label{prob:values}
Which values between $\addN$ and $\fb$ can $\fb(E)$ take for separable Banach lattices $E$ as in Theorem~\ref{thm:values}? In particular, is $\addN<\fb(E)<\fb$ consistent for some such $E$?
\end{problem}

The last problem asks for further spaces in which \IL\ holds.

\begin{problem}
Which order unit norms are order continuous? For unital JB-algebras \cite{HOS84}, are the finite direct sums of finite-dimensional algebras and spin factors the only examples?
\end{problem}

\end{document}